\documentclass[letterpaper,11pt]{article}
\usepackage[T1]{fontenc}
\usepackage[utf8]{inputenc}
\usepackage{lmodern}
\usepackage[expansion=false]{microtype}

\usepackage{amsmath,amssymb,amsthm}
\usepackage{xcolor}
\usepackage{hyperref}
\usepackage{bookmark}
\hypersetup{unicode=true,colorlinks=true,
 linkcolor=blue!45!black,citecolor=blue!45!black,urlcolor=blue!45!black,
 pdfauthor={Zhi Yin, Xinmin Hou},
 pdftitle={Total Excess and Long Cycles in Random Subgraphs under an Average-Degree Condition}}
\theoremstyle{plain}
\newtheorem{theorem}{Theorem}[section]
\newtheorem{lemma}[theorem]{Lemma}
\newtheorem{proposition}[theorem]{Proposition}
\newtheorem{corollary}[theorem]{Corollary}

\newtheorem{conjecture}[theorem]{Conjecture}
\theoremstyle{remark}

\numberwithin{equation}{section}
\newcommand{\E}{\mathbb E}
\newcommand{\Prob}{\mathbb P}
\newcommand{\one}{\mathbf 1}
\newcommand{\eqnlabel}[1]{\refstepcounter{equation}\label{#1}}
\newcommand{\eqnmark}{\eqno(\theequation)}
\title{Long Cycles in Random Subgraphs under an Average Degree Condition}
\author{Xinmin Hou$^{a,b}$ \quad Zhi Yin$^{a}$\\[2mm]
\small $^{a}$School of Mathematical Sciences,\\
\small University of Science and Technology of China, Hefei 230026, Anhui, China\\
\small $^{b}$Hefei National Laboratory,\\
\small University of Science and Technology of China, Hefei 230088, Anhui, China\\[1mm]
\small\href{mailto:xmhou@ustc.edu.cn}{\texttt{xmhou@ustc.edu.cn}}\quad
\href{mailto:yinzhi@mail.ustc.edu.cn}{\texttt{yinzhi@mail.ustc.edu.cn}}}
\date{}

\begin{document}
\maketitle

\begin{abstract}
We prove a conjecture of Krivelevich and Samotij on long cycles in random subgraphs of graphs of large average degree. For every $\varepsilon>0$, there are constants $d_0,\gamma,a>0$ with the following property. Let $G$ be an $n$-vertex finite simple graph of average degree $d\ge d_0$, and let $G_p$ be the subgraph of $G$ obtained by retaining each edge independently with probability $p$. If $p\in[(1+\varepsilon)/d,1]$, then
$$
\Prob\bigl(G_p\text{ contains a cycle of length at least }\gamma d\bigr)
\ge 1-2e^{-an}.
$$
This extends the classical supercritical long-cycle phenomenon in the Erd\H{o}s--R\'enyi random graph to arbitrary host graphs under an average-degree assumption, even when the degrees vary widely and many vertices are isolated.
We split high-degree vertices to bound the maximum degree at the cost of a small loss in average degree. In the resulting graph, repeated truncated searches turn a local search estimate into a linear lower bound on the expected number of vertices in large components.
The method of Krivelevich and Samotij then yields a long cycle via the total excess and depth-first search.
The appendix gives an alternative proof of the excess bound using multitype Poisson branching processes and obtains an explicit lower bound on the expected total excess.
\end{abstract}

\section{Introduction}
\label{sec:intro}

In the Erd\H{o}s--R\'enyi random graph $G(n,p)$, each pair of distinct vertices forms an edge independently with probability $p$.
What is the internal structure of the giant component that emerges as $p$ crosses $1/n$?
For every fixed $\varepsilon>0$, the classical phase transition theorem of Erd\H{o}s and R\'enyi~\cite{ER} guarantees that $G(n,(1+\varepsilon)/n)$ contains a component of order proportional to $n$ with probability tending to $1$ as $n\to\infty$.
A large component, however, need not contain a long path or cycle. Do paths and cycles of length proportional to $n$ appear throughout the supercritical regime?

Ajtai, Koml\'os and Szemer\'edi~\cite{AKSlong} gave an affirmative answer for paths.
Krivelevich and Sudakov~\cite{KSu} subsequently gave a short proof using depth-first search (DFS).
By first finding a long path and then adding an independent round of random edges to close a long subpath into a cycle, one also obtains a cycle of linear length with high probability for every fixed supercritical parameter~\cite[Section~3, item~2]{KSu}.
A natural question is whether analogous long-path and long-cycle results hold for random subgraphs of more general host graphs.

For a finite simple graph $G$ and $p\in[0,1]$, let $G_p$ be the random spanning subgraph obtained by retaining each edge independently with probability $p$. Write $d=d(G)=2|E(G)|/|V(G)|$ for the average degree of $G$.
Taking $G=K_n$, the complete graph on $n$ vertices, gives $G(n,p)=(K_n)_p$.
Since $d(K_n)=n-1$, the classical threshold suggests that the corresponding threshold for a general host graph should be near $1/d$.

A natural target is a cycle of length proportional to $d$.
Indeed, the Erd\H{o}s--Gallai theorem~\cite{EG} guarantees that every graph of average degree $d\ge2$ contains a cycle of length at least $\lfloor d\rfloor+1$. For integer $d$, a disjoint union of copies of $K_{d+1}$ shows that no general bound proportional to the total number of vertices is possible.
If $p$ exceeds $1/d$ by a fixed proportion, does the random subgraph still contain a cycle of length proportional to $d$ with high probability?

Krivelevich and Sudakov~\cite[Theorem~4]{KSu} extended their DFS argument to graphs of large minimum degree, obtaining long paths in their random subgraphs.
Krivelevich and Samotij~\cite{KS} proved a corresponding result for long cycles in the supercritical regime.
These results rely on a minimum-degree hypothesis. An average-degree bound allows large variations in degree and many isolated vertices.
Every graph of average degree $d$ contains a nonempty subgraph of minimum degree at least $d/2$. Applying the minimum-degree results to that subgraph requires a retention probability with coefficient close to $2$ and leaves open the case $p=(1+\varepsilon)/d$ for arbitrarily small fixed $\varepsilon>0$.

Krivelevich and Samotij posed this average-degree version of the supercritical long-cycle problem. Christoph, Morawski and Wigderson~\cite[Conjecture~5.3]{CMWcritical} restated it as follows.

\begin{conjecture}[{Krivelevich--Samotij~\cite[Section~6.3]{KS}, \cite[Conjecture~5.3]{CMWcritical}}]\label{conj:long-cycle}
For every $\varepsilon>0$, there exist $d_0,\gamma>0$ such that if $G$ is an $n$-vertex finite simple graph of average degree $d\ge d_0$ and $p\ge(1+\varepsilon)/d$, then
$$
\Prob\bigl(G_p\text{ contains a cycle of length at least }\gamma d\bigr)=1-o(1),
$$
where $o(1)$ tends to $0$ as $n\to\infty$.
\end{conjecture}

We prove the conjecture with a failure probability exponentially small in the number of vertices of the host graph.

\begin{theorem}
\label{thm:cycle}
For every $\varepsilon>0$, there exist $d_0,\gamma,a>0$ such that for every $n$-vertex finite simple graph $G$ of average degree $d\ge d_0$ and every $p\in[(1+\varepsilon)/d,1]$,
\eqnlabel{eq:cycle}
$$
\Prob\bigl(G_p\text{ contains a cycle of length at least }\gamma d\bigr)
\ge 1-2e^{-an}.
\eqnmark
$$
\end{theorem}

The constants depend only on $\varepsilon$, so Theorem~\ref{thm:cycle} implies Conjecture~\ref{conj:long-cycle}.

\subsection{Related work}
We begin with the complete-graph case $G(n,p)$.
In the subcritical regime, the theorem of Erd\H{o}s and R\'enyi~\cite{ER} shows that for fixed $\varepsilon\in(0,1)$ and $p\le(1-\varepsilon)/n$, all components of $G(n,p)$ have order $O_\varepsilon(\log n)$ with high probability.
Thus a long-cycle result uniform over all host graphs cannot hold with the threshold coefficient $1$ replaced by any fixed smaller constant.

In the supercritical regime, the argument of Krivelevich and Sudakov~\cite[Section~3, item~2]{KSu} gives, for every fixed $\varepsilon>0$, a constant $\alpha=\alpha(\varepsilon)>0$ such that $G(n,p)$ contains a cycle of length at least $\alpha n$ with high probability whenever $p\ge(1+\varepsilon)/n$.

For larger values of the coefficient in the retention probability, a cycle can cover almost all vertices. For every $\eta\in(0,1)$, there is a constant $C=C(\eta)$ such that, whenever $p\ge C/n$, the graph $G(n,p)$ contains a cycle of length at least $(1-\eta)n$ with high probability. This follows from more precise estimates of Frieze~\cite{FriezeCycles} for long cycles in sparse random graphs.

For general host graphs, a number of results on long paths and cycles are known under a minimum-degree hypothesis.
Krivelevich and Sudakov~\cite[Theorem~4]{KSu} proved that for every fixed $\varepsilon>0$ and every graph $G$ of minimum degree at least $k$, if $p\ge(1+\varepsilon)/k$, then $G_p$ contains a path of length $\Omega_\varepsilon(k)$ with probability tending to $1$ as $k\to\infty$.
For long cycles just above the threshold, Krivelevich and Samotij proved the following bound.

\begin{theorem}[{Krivelevich--Samotij~\cite[Corollary~1.2]{KS}}]
\label{thm:known-min-cycle}
For every $\varepsilon>0$, there exist $\delta>0$ and a positive integer $k_0$ such that, for every integer $k\ge k_0$, every finite simple graph $G$ of minimum degree at least $k$, and every $p\in[(1+\varepsilon)/k,1]$,
$$
\Prob\bigl(G_p\text{ contains a cycle of length at least }\delta k\bigr)
\ge 1-e^{-\delta k}.
$$
\end{theorem}

For larger retention probabilities, Krivelevich, Lee and Sudakov~\cite{KLS} showed that when $pk\to\infty$, the random subgraph contains both a path and a cycle of length at least $(1-o(1))k$ with high probability, again as $k\to\infty$.

Under an average-degree hypothesis, Christoph, Morawski and Wigderson proved the following large-component result.

\begin{theorem}[{Christoph--Morawski--Wigderson~\cite[Theorem~1.2]{CMWcritical}}]
\label{thm:known-component}
For every $\varepsilon>0$, there exists $\gamma>0$ such that, for every $n$-vertex finite simple graph $G$ of average degree $d>0$ and every $p\in[(1+\varepsilon)/d,1]$,
$$
\Prob\bigl(G_p\text{ contains a component with at least }\gamma d\text{ vertices}\bigr)=1-o(1),
$$
where $o(1)$ tends to $0$ as $n\to\infty$.
\end{theorem}

A large component alone does not guarantee a long path or cycle, so one needs more information about its structure.

Under an average-degree assumption, Christoph, M\"uyesser and Wigderson~\cite[Theorem~1.1]{CMWrobust} proved that, for every $\eta\in(0,1)$, there is a constant $K=K(\eta)>0$ such that every $n$-vertex finite simple graph $G$ of average degree $d\ge K$ satisfies the following: whenever $p\in[K/d,1]$, the random subgraph $G_p$ contains a cycle of length at least $(1-\eta)d$ with probability tending to $1$ as $n\to\infty$.

This result guarantees a cycle whose length is arbitrarily close to the average degree, provided the coefficient in the retention probability is sufficiently large. Theorem~\ref{thm:cycle} allows that coefficient to be arbitrarily close to $1$, with the guaranteed ratio of cycle length to average degree depending on the distance above criticality.

Long paths are also a special case of tree embeddings. The classical Erd\H{o}s--S\'os conjecture asserts that every graph of average degree greater than $k-1$ contains every tree with $k$ edges.
Section~\ref{sec:conclusion} discusses progress and open questions concerning universality for families of trees under random edge deletion.

\subsection{Expected total excess}
To prove Theorem~\ref{thm:cycle}, we first establish an estimate that holds uniformly over all host graphs.

For a finite graph $H$, let $C_H(v)$ denote the vertex set of the component containing $v$, and let $\kappa(H)$ be the number of components, including isolated vertices. Define the \emph{total excess} of $H$ by
\eqnlabel{eq:total-excess}
$$
X(H)=e(H)-|V(H)|+\kappa(H).
\eqnmark
$$
If we choose a spanning tree in each component, then $X(H)$ counts the edges outside these trees. Equivalently, it is the dimension of the cycle space of $H$.

Krivelevich and Samotij used the total excess as an intermediate quantity in their long-cycle argument.
For graphs of large average degree, they obtained a lower bound on its expectation by counting isolated vertices~\cite[Section~6.3]{KS}.
We recall this estimate below. 
For an $n$-vertex graph $G$ of average degree $d$ and $0<p<1$, Jensen's inequality gives
$$
\E\kappa(G_p)\ge\sum_{v\in V(G)}(1-p)^{d_G(v)}\ge n(1-p)^d.
$$
Fix $c>1$ and take $p=c/d$ for $d>c$. Since $\E e(G_p)=pnd/2$, as $d\to\infty$ we obtain
$$
\frac{\E X(G_{c/d})}{n}
\ge\frac c2-1+\left(1-\frac cd\right)^d
=\frac c2-1+e^{-c}+o(1).
$$
Let $c_0\approx1.59362$ be the unique positive root of $c/2-1+e^{-c}=0$. This estimate gives a positive linear lower bound for all sufficiently large $d$ only if $c>c_0$.
The next theorem gives such a bound for every $c>1$ once the average degree is sufficiently large.

\begin{theorem}
\label{thm:excess}
For every $\varepsilon>0$, there exist constants $d_{\mathrm{ex}}>1+\varepsilon$ and $\eta>0$, depending only on $\varepsilon$, such that for every $n$-vertex finite simple graph $G$ of average degree $d\ge d_{\mathrm{ex}}$ and every $p\in[(1+\varepsilon)/d,1]$,
\eqnlabel{eq:excess}
$$
\E X(G_p)\ge\eta n.
\eqnmark
$$
\end{theorem}

We give two proofs of Theorem~\ref{thm:excess}. The proof in the main text follows the two-round approach of Krivelevich and Samotij and shows how vertex splitting and repeated searches supply the first-round estimate needed under an average-degree assumption. A second proof, given in Appendix~\ref{app:branching}, uses multitype Poisson branching processes and yields the following quantitative strengthening.
For $c>1$, let $q(c)\in(0,1)$ be the unique solution below $1$ of $q=e^{-c(1-q)}$, and set $q(1)=1$. This is the extinction probability of a single-type $\operatorname{Poisson}(c)$ branching process. Write
\eqnlabel{eq:scalar-comparison}
$$
\Psi(c)=\frac c2-1+q(c)-\frac c2q(c)^2,\qquad c\ge1.
\eqnmark
$$

\begin{proposition}[A quantitative lower bound on the total excess]
\label{prop:quantitative-excess}
Let $G$ be an $n$-vertex finite simple graph of average degree $d$. If $c>1$, $d>c$, and $p=c/d$, then
\eqnlabel{eq:quantitative-excess}
$$
\frac{\E X(G_p)}n
\ge\Psi(c)-\frac{c^2}{4(d-c)}.
\eqnmark
$$
\end{proposition}

Appendix~\ref{app:branching} gives the proof and shows that $\Psi(c)>0$ for every $c>1$. Fixing $c=1+\varepsilon$ and taking $d$ sufficiently large therefore gives the positive linear lower bound in Theorem~\ref{thm:excess}. The result for larger retention probabilities follows by monotonicity.

\subsection{Proof outline}

Our proof follows the approach of Krivelevich and Samotij (see~\cite[Section~5]{KS}): two rounds of percolation and a bad-set argument first give a linear lower bound on the expected total excess, and concentration inequalities and depth-first search (DFS) then yield a long cycle. To use this approach under an average-degree assumption, we first need a linear lower bound on the expected total number of vertices in large components after the first round. Under a minimum-degree assumption, every vertex has a uniformly positive probability of belonging to a large component (see~\cite[Theorem~9]{KS}), so summing over all vertices gives the required estimate. An average-degree assumption allows isolated vertices, so this argument no longer applies. Since the existence of a long cycle is monotone in the retention probability, it suffices to consider $p=(1+\varepsilon)/d$, which we fix below. We first establish the expectation bound for the total excess when $0<\varepsilon\le1$.

We first split vertices of high degree, retaining every edge, increasing the total number of vertices by only a small proportion, and bounding the maximum degree by $O_\varepsilon(d)$. Write $H$ for the resulting graph and let $N=|V(H)|$. Given an integer $K\ge2$, take the first-round retention probability to be $p_1=(1+\varepsilon/2)/d$. During the first round of percolation on $H$, we repeatedly choose a suitable root in the current remaining host graph and run a truncated search until it discovers $K$ vertices or exhausts the root's component in the remaining percolated graph, then delete the discovered vertices. Every previously exposed edge has at least one deleted endpoint. Thus, conditional on the complete record of the preceding truncated searches, the edges inside the remaining graph are still retained independently with the first-round retention probability. The maximum-degree bound controls the loss of average degree caused by deleting vertices, allowing us to run a number of truncated searches equal to a constant multiple of $N/K$ while maintaining the hypotheses of the local estimate of Christoph, Morawski and Wigderson (see~\cite[Lemma~3.1(b)]{CMWcritical}). Provided $d$ is sufficiently large in terms of $K$, the conditional probability that each truncated search succeeds has a positive lower bound independent of $K$. Let $S$ be the union of the vertex sets of all components with at least $K$ vertices in the full first-round percolated graph. Each successful truncated search contributes $K$ previously uncounted vertices to $S$, giving
$$
\E|S|\ge\alpha N,
$$
where $\alpha>0$ is independent of $K$.

We next need to show that $S$ spans sufficiently many host edges. Since $\E|S|\ge\alpha N$ and $|S|\le N$, the event $|S|\ge\alpha N/2$ has a positive lower bound on its probability. On the other hand, each component comprising $S$ contains a spanning tree, so $S$ spans at least $|S|/2$ edges retained in the first round. A Chernoff bound and a union bound over all large vertex sets show that, outside an event of sufficiently small probability, every vertex set $B$ with $|B|\ge\alpha N/2$ and at least $|B|/2$ first-round retained edges spans at least a positive constant multiple of $d|B|$ host edges, where the constant depends only on $\varepsilon$. By making the exceptional probability smaller than half the preceding positive probability bound and applying this conclusion to $S$, we find that, with a positive probability depending only on $\varepsilon$, the number of host edges inside $S$ is at least a positive constant multiple of $dN$. Taking expectations gives the required host-edge bound.

We then perform a second round of percolation independently of the first. Take the second-round retention probability to be $p_2=\varepsilon/(2d)$, so that the retention probability of the union of the two rounds satisfies $p_1+p_2-p_1p_2\le p$. After subtracting the expected loss from edges retained in both rounds, the expected number of new edges inside $S$ in the second round still has a linear lower bound; this loss is at most $O_\varepsilon(N/d)$ and can be controlled by increasing $d$. For every percolation outcome, at most $N/K$ of these new edges are used to merge distinct first-round components, and each remaining edge increases the total excess. Since the constant in the linear gain is independent of $K$, we may first choose $K$ sufficiently large that this gain exceeds the loss from merging components, and then choose $d$ sufficiently large. The vertex-splitting comparison and monotonicity in the retention probability transfer the resulting expectation bound for the total excess to $G_p$. When $\varepsilon>1$, we use the expectation bound for $\varepsilon=1$ and increase the average-degree threshold; monotonicity then gives the expectation bound at the original retention probability $p=(1+\varepsilon)/d$.

Next, for any $\varepsilon>0$, we turn this expectation bound into a long cycle in $G_p$ at the original retention probability $p=(1+\varepsilon)/d$. Changing the state of one edge changes the total excess by at most $1$. McDiarmid's bounded differences inequality for Bernoulli variables gives a lower-tail estimate on the scale
$$
pe(G)=(1+\varepsilon)n/2.
$$
Thus, with probability $1-e^{-\Omega_\varepsilon(n)}$, the total excess $X(G_p)$ is at least a positive constant multiple of $n$.

We then run full-graph DFS on $G_p$, exposing the states of host edges only when the search requires them. At the end of the search, the retained edges among those still unexposed are precisely the non-tree edges, and their number is $X(G_p)$. Each unexposed host edge joins a vertex to one of its ancestors in the search tree; conditional on the complete search record, these edges are still retained independently with probability $p$. Among them, at most $\gamma dn$ candidate edges form cycles of length less than $\gamma d$ with the tree paths between their endpoints. Conditional on the complete search record, the expected number of retained edges among these candidates is at most $(1+\varepsilon)\gamma n$. Choosing $\gamma$ sufficiently small and applying an exponential moment estimate shows that, with probability $1-e^{-\Omega_\varepsilon(n)}$, this number is smaller than the linear lower bound on the total excess obtained above. Combining this with the preceding lower bound on the total excess and taking a union bound over the two failure events shows that, with probability $1-e^{-\Omega_\varepsilon(n)}$, some retained non-tree edge forms a cycle of length at least $\gamma d$ with the tree path between its endpoints.

\subsection{Notation and organization}
All graphs are finite and simple, and all logarithms are natural. For a positive integer $m$, write $[m]=\{1,\ldots,m\}$.
We write $e(G)=|E(G)|$, and denote the degree of $v$ by $d_G(v)$. Write $d(G),\delta(G),\Delta(G)$ for the average, minimum and maximum degrees of $G$, respectively.
For $S\subseteq V(G)$, let $G[S]$ be the induced subgraph on $S$, write $e_G(S)=e(G[S])$, and let $G-S=G[V(G)\setminus S]$.
For graphs $F_1,F_2$ on the same vertex set $V$, write $F_1\setminus F_2=(V,E(F_1)\setminus E(F_2))$. Thus the difference retains all vertices of $F_1$ and deletes precisely the edges common to both graphs.
The length of a path or cycle is its number of edges. Unless stated otherwise, an event holds ``with high probability'' if its probability tends to $1$ as the order of the host graph tends to infinity. For every $n$-vertex host graph $G$, we fix a labeling $V(G)=[n]$, which its subgraphs inherit. We fix a separate labeling for the graph obtained by vertex splitting to determine the order of choices during the search.

The rest of the paper is organized as follows. Section~\ref{sec:prelim} collects the search framework and concentration inequalities used throughout the proof. Section~\ref{sec:components} develops the first-round estimates, bounding the number of vertices in large components and the number of host edges among them. Section~\ref{sec:sprinkling} uses a second round to prove Theorem~\ref{thm:excess} and then establishes a lower-tail bound for the total excess. Section~\ref{sec:cycle-proof} proves Theorem~\ref{thm:cycle} using depth-first search on the original graph. Section~\ref{sec:conclusion} concludes with related questions on tree universality after percolation, and Appendix~\ref{app:branching} gives a branching process proof of the excess bounds.

\section{Preliminaries}
\label{sec:prelim}

We first describe component search and depth-first search, then give a local estimate for the probability of discovering sufficiently many vertices from a suitable root.
We also collect a binomial upper-tail bound for the first-round host-edge estimate and McDiarmid's inequality for the lower tail of the total excess.

\subsection{Truncated search and DFS}
\label{subsec:dfs}

Let $G$ be a finite simple graph with vertex set $[n]$, and let $p\in[0,1]$.
In $G_p$, each host edge is retained independently with probability $p$.
We search components by exposing these retention states one edge at a time.
The search starts at a specified vertex $i$, which is initially the only discovered vertex.
At each step, select an unexposed host edge with one discovered endpoint and one undiscovered endpoint, and expose its retention state.
Add its undiscovered endpoint to the discovered set if the edge is retained.
Edges are selected according to a fixed rule depending only on the host graph and the information already exposed.
The search in this component ends when no such edge remains.
Every discovered vertex is connected to $i$ by retained edges.
When the search ends, all host edges between the discovered vertices and the remaining vertices have been exposed and found not to be retained.
Thus the discovered vertex set is precisely $C_{G_p}(i)$.

Each host edge is exposed at most once.
The search history determines which edge is exposed next. Since distinct host edges are retained independently, the conditional distribution of its state given the search so far is $\operatorname{Bernoulli}(p)$.
The search can equivalently be implemented by independently generating a $\operatorname{Bernoulli}(p)$ random variable as the state of each new edge when it needs to be exposed.
Given a positive integer $K$, stop the component search above as soon as $K$ vertices have been discovered, counting the root; we call this process a \emph{truncated search}.
The truncated search succeeds if it discovers $K$ vertices and fails otherwise; it succeeds if and only if $|C_{G_p}(i)|\ge K$.

We next describe a specific edge selection rule: depth-first search (DFS).
Let $W$ be the set of vertices that have been fully searched, let $U$ be the set of undiscovered vertices,
and let the stack $P$ record the current search path. Its top vertex is the one currently being processed.
Initially, all host edges are unexposed, and we set
$$
(W,P,U)=(\emptyset,(i),[n]\setminus\{i\}).
$$
While $P$ is nonempty, let $j$ be its top vertex and proceed as follows.
\begin{enumerate}
\item If there is an unexposed host edge $jk$ with $k\in U$,
choose the smallest-labelled such vertex $k$, expose the state of the edge $jk$, and mark it as exposed.
If the edge is retained, move $k$ from $U$ onto the stack $P$.
\item If no such edge exists, pop $j$ from the stack $P$ and add it to $W$.
\end{enumerate}

The search in this component ends when $P$ first becomes empty, at which point $W=C_{G_p}(i)$.
To search the entire graph, start from
$$
(W,P,U)=(\emptyset,\emptyset,[n]).
$$
Whenever $P$ is empty and $U$ is nonempty, move the smallest-labelled vertex of $U$ into $P$ as a new root,
and continue the steps above until both $P$ and $U$ are empty.
The edges exposed and retained during the search are exactly those used to discover new vertices. Together with all vertices, these edges form a rooted spanning forest of $G_p$, with each tree corresponding to a connected component of $G_p$.

\subsection{Search from a suitable root}
\label{subsec:root-growth}

The local search lemma of Christoph--Morawski--Wigderson uses the spectral radius of the host graph to describe the growth of a component during a search. Vertex weights account for the different contributions of vertices when degrees vary widely.

Assign each vertex $u$ a fixed weight $w(u)\in[0,1]$, and for a vertex set $U\subseteq V(J)$ write
$$
w(U)=\sum_{u\in U}w(u).
$$
When all vertex weights are $1$, $w(U)$ is simply the number of vertices in $U$.

\begin{lemma}[{Christoph--Morawski--Wigderson~\cite[Lemma~3.1(b)]{CMWcritical}}]
\label{lem:cmw-local}
For every $0<\delta\le1$, there exists $\gamma>0$ such that the following holds.
Let $J$ be a finite simple graph, let $\lambda>0$, and suppose that the weights $w:V(J)\to[0,1]$ satisfy
$$
\sum_{u\in N_J(x)}w(u)\ge\lambda w(x)
\qquad(x\in V(J)).
$$
If $p\in[(1+\delta)/\lambda,1]$, then for every vertex $v\in V(J)$ fixed in advance and every $C\ge0$,
$$
\Prob\bigl(
|C_{J_p}(v)|\le\gamma\lambda,\;
w(C_{J_p}(v))\ge C
\bigr)
\le
\exp\left(-\frac{\delta^2C}{18}\right).
$$
\end{lemma}

The original lemma asserts only the existence of $\gamma>0$, but its proof explicitly takes $\gamma=\delta/6$.
The hypothesis on the weights generalizes a minimum-degree condition. When $w\equiv1$, it reads $d_J(x)\ge\lambda$ for every $x$. In the lemma, $\lambda$ is any positive parameter satisfying the weight condition. We will take $\lambda$ to be the spectral radius and use a corresponding eigenvector for the weights.

For a graph $J$ containing at least one edge, write $\lambda(J)$ for the spectral radius of its adjacency matrix.
Since the adjacency matrix is symmetric and nonnegative, $\lambda(J)$ is also its largest eigenvalue.
Taking the all-$1$ vector in the Rayleigh quotient gives $\lambda(J)\ge d(J)$.

\begin{corollary}[The success probability of a truncated search]
\label{cor:root-growth}
Let $0<\delta\le1$, suppose that the graph $J$ satisfies $\lambda=\lambda(J)>0$,
and let $p\in[(1+\delta)/\lambda,1]$.
Then there exists a vertex $v$, determined solely by the host graph $J$, such that the following holds for every integer $K$ satisfying
$$
1\le K\le\frac{\delta\lambda}{6}.
$$
For a truncated search in $J_p$ from $v$ with threshold $K$, using any fixed edge selection rule allowed in Section~\ref{subsec:dfs}, we have
\eqnlabel{eq:root-growth}
$$
\Prob\bigl(\text{the truncated search succeeds}\bigr)
\ge1-\exp\left(-\frac{\delta^2}{18}\right).
\eqnmark
$$
\end{corollary}

\begin{proof}
By the Perron--Frobenius theorem, take a nonnegative eigenvector $w$ of the adjacency matrix of $J$
corresponding to $\lambda$, and normalize it so that $\max_u w(u)=1$.
Then $w\in[0,1]^{V(J)}$, and
$$
\sum_{u\in N_J(x)}w(u)=\lambda w(x)
\qquad(x\in V(J)),
$$
so the weight condition of Lemma~\ref{lem:cmw-local} is satisfied.

Fix a vertex $v$ with $w(v)=1$.
Since the root always belongs to its own component, every percolation outcome satisfies
$$
w(C_{J_p}(v))\ge w(v)=1.
$$
By the search rules in Section~\ref{subsec:dfs}, the search fails if and only if $|C_{J_p}(v)|<K$.
Taking $C=1$ and $\gamma=\delta/6$ in Lemma~\ref{lem:cmw-local}, and using $K\le\delta\lambda/6$, gives
$$
\begin{aligned}
\Prob\bigl(\text{the truncated search fails}\bigr)
&=\Prob\bigl(|C_{J_p}(v)|<K\bigr)\\
&\le\Prob\left(
|C_{J_p}(v)|\le\frac{\delta\lambda}{6},\;
w(C_{J_p}(v))\ge1
\right)\\
&\le\exp\left(-\frac{\delta^2}{18}\right).
\end{aligned}
$$
Taking the complementary event proves the claim.
\end{proof}

\subsection{Concentration inequalities}
\label{subsec:binomial-tail}
\label{subsec:mcdiarmid}

The argument excluding bad sets uses the following standard upper-tail bound for binomial random variables.

\begin{lemma}[A binomial upper-tail bound]
\label{lem:binomial-tail}
Let $Z\sim\operatorname{Bin}(m,p)$, where $m$ is a nonnegative integer and $p\in[0,1]$, and write $\mu=mp$. If $\mu>0$ and $a\ge\mu$ is real, then
$$
\Prob(Z\ge a)\le\left(\frac{e\mu}{a}\right)^a.
$$
If $\mu=0$ and $a>0$, then $\Prob(Z\ge a)=0$.
\end{lemma}

\begin{proof}
For $\mu>0$, set $t=\log(a/\mu)\ge0$. By Markov's inequality, independence, and the inequality $1+x\le e^x$, we obtain
$$
\begin{aligned}
\Prob(Z\ge a)
&\le e^{-ta}\E e^{tZ}
=e^{-ta}(1-p+pe^t)^m\\
&\le\exp\bigl(-ta+mp(e^t-1)\bigr)
=\exp\bigl(a-\mu-a\log(a/\mu)\bigr)
\le\left(\frac{e\mu}{a}\right)^a.
\end{aligned}
$$
For $\mu=0$, the random variable $Z$ is zero almost surely.
\end{proof}

For functions of independent Bernoulli variables, the following form of McDiarmid's inequality incorporates the retention probability $p$ into the lower-tail bound.

\begin{lemma}[{McDiarmid~\cite[Theorem~3.8]{McDiarmid}}]
\label{lem:mcdiarmid}
Let $\xi_1,\ldots,\xi_m$ be independent $\operatorname{Bernoulli}(p)$ random variables, where $m\ge1$ and $0<p<1$.
Suppose that changing any one coordinate changes the value of $f:\{0,1\}^m\to\mathbb R$ by at most $1$.
Write $Z=f(\xi_1,\ldots,\xi_m)$. For every $t>0$,
$$
\Prob(Z\le\E Z-t)
\le\exp\left(-\frac{t^2}{2(mp+t/3)}\right).
$$
\end{lemma}

Applying the cited theorem to $-f$ gives this lower-tail bound.
Each one-step deviation has absolute value at most $1$, and the sum of the conditional variances is at most $mp(1-p)\le mp$.

\section{First-round percolation}
\label{sec:components}

We first control the maximum degree by vertex splitting, then use repeated truncated searches to obtain a linear lower bound on the expected number of vertices in large components after the first round.
We next bound the number of host edges among these vertices. These estimates will supply the second-round argument in Section~\ref{sec:sprinkling}.

\subsection{Vertex splitting}

When the maximum degree is too large, deleting even a few vertices may remove many host edges,
which makes repeated application of the local search result difficult.
We therefore distribute the incident edges of each high-degree vertex among several copies of that vertex.
This operation preserves all edges, increases the number of vertices only slightly, and allows a lower bound on total excess to be transferred back to the original graph.

\begin{lemma}[Vertex-splitting reduction]
\label{lem:splitting}
Let $G$ be a finite simple graph with average degree $d$ and $n$ vertices, and let $D$ be a positive integer.
By splitting vertices, one can obtain a finite simple graph $H$ whose number of vertices $N$ satisfies
\eqnlabel{eq:splitting-parameters}
$$
n\le N\le n+\frac{nd}{D},\qquad
e(H)=e(G)=\frac{nd}{2},\qquad
\Delta(H)\le D,\qquad
d(H)=\frac{nd}{N}.
\eqnmark
$$
Moreover, there is a fixed bijection between the edge sets of $G$ and $H$.
For any $p\in[0,1]$, if corresponding edges are given the same retention states, then
\eqnlabel{eq:splitting-excess}
$$
X(H_p)\le X(G_p).
\eqnmark
$$
\end{lemma}

\begin{proof}
For each nonisolated vertex $v$, partition its incident edges into
$\lceil d_G(v)/D\rceil$ groups, each containing at most $D$ edges,
and replace $v$ by the corresponding number of vertex copies.
Each original edge belongs to a unique group at each endpoint. Join the two copies corresponding to those groups.
Leave the original isolated vertices unchanged.
Since $G$ is simple, the resulting graph $H$ is also simple, and its edges are in one-to-one correspondence with the original edges.
Each copy has degree at most $D$, and
$$
N-n
=\sum_{v:d_G(v)>0}
\left(\left\lceil\frac{d_G(v)}D\right\rceil-1\right)
\le\sum_v\frac{d_G(v)}D
=\frac{nd}{D}.
$$
This proves~\eqref{eq:splitting-parameters}.

Fix an arbitrary assignment of edge retention states.
Identifying all copies of each original vertex turns $H_p$ into $G_p$ without changing the number of retained edges.
Each identification of two copies reduces the number of vertices by $1$. If the copies were in different components, the number of components also decreases by $1$, leaving the total excess unchanged. If they were in the same component, the number of components stays the same and the total excess increases by $1$.
Thus the total excess cannot decrease after all identifications, proving~\eqref{eq:splitting-excess}.
\end{proof}

\subsection{Vertices in large components}

Once the maximum degree is controlled, deleting a small proportion of the vertices causes only a controlled loss in average degree.
We first choose this proportion small enough that the remaining graph still satisfies the supercriticality condition of the local search lemma.
We then repeatedly search from a suitable root until $K$ vertices have been discovered or the current component has been exhausted.
This permits sufficiently many rounds, with a success probability bounded below independently of $K$.

\begin{lemma}[A lower bound on the expected number of vertices in large components]
\label{lem:large-mass}
Let $0<\varepsilon\le1$, and set
\eqnlabel{eq:mass-constants}
$$
\alpha=\frac{\varepsilon^4}{10^6}.
\eqnmark
$$
Fix an integer $K\ge2$. Let $H$ be a finite simple graph on $N$ vertices satisfying
\eqnlabel{eq:mass-degree-threshold}
$$
N\ge d\ge\frac{1000K}{\varepsilon^2},
\eqnmark
$$
and
$$
d(H)\ge\left(1-\frac{\varepsilon}{8}\right)d,
\qquad
\Delta(H)\le\frac{10d}{\varepsilon}.
$$
Let $p_1=(1+\varepsilon/2)/d$, and let $S$ be the union of the vertex sets of all components of $H_{p_1}$ containing at least $K$
vertices. Then
\eqnlabel{eq:large-mass}
$$
\E|S|\ge\alpha N.
\eqnmark
$$
\end{lemma}

\begin{proof}
Generate the edge states of $H_{p_1}$ independently in advance, and expose them only as needed during the search.
Set
$$
T=\left\lfloor\frac{\varepsilon^2N}{500K}\right\rfloor.
$$
We perform $T$ rounds of truncated search by applying Corollary~\ref{cor:root-growth} iteratively.
At the end of each round, we delete all vertices discovered in that round and continue searching in the remaining host graph.

Suppose that the first $\ell-1$ rounds have been completed, where $1\le\ell\le T$.
Denote the set of vertices already deleted by $R_\ell$, with $R_1=\emptyset$ initially, and set
$$
J_\ell=H-R_\ell,\qquad \lambda_\ell=\lambda(J_\ell).
$$
We first verify that Corollary~\ref{cor:root-growth} applies to $J_\ell$ conditional on the preceding search record.

Each edge exposed in an earlier round had a discovered endpoint at the time of exposure, and that vertex was deleted at the end of that round.
Thus each exposed edge has at least one endpoint in $R_\ell$, and no edge internal to $J_\ell$ has been exposed.
Conditioned on the complete search record so far, $J_\ell$ is determined, and this record specifies only the states of exposed edges.
Consequently, the internal edges of $J_\ell$ are still retained mutually independently with probability $p_1$.

We now verify the parameter conditions required by Corollary~\ref{cor:root-growth}.
Since $0<\varepsilon\le1$ and $K\ge2$, we have $d\ge1000K/\varepsilon^2\ge2$, and hence $0<\varepsilon/4\le1$ and $0<p_1<1$.
At most $K$ vertices are deleted in each round, so
$$
|R_\ell|\le(\ell-1)K\le TK\le\frac{\varepsilon^2N}{500}<N.
$$
Each deleted vertex is incident to at most $10d/\varepsilon$ host edges, so
$$
\begin{aligned}
e(J_\ell)
&\ge e(H)-\frac{10d}{\varepsilon}|R_\ell|\\
&\ge\frac12\left(1-\frac{\varepsilon}{8}\right)dN-\frac{\varepsilon dN}{50}.
\end{aligned}
$$
Hence,
\eqnlabel{eq:residual-average-degree}
$$
\begin{aligned}
\lambda_\ell\ge d(J_\ell)
&=\frac{2e(J_\ell)}{N-|R_\ell|}
\ge\left(1-\frac{\varepsilon}{8}-\frac{\varepsilon}{25}\right)d\\
&\ge\left(1-\frac{\varepsilon}{6}\right)d>0.
\end{aligned}
\eqnmark
$$
Since $0<\varepsilon\le1$,
$$
p_1\lambda_\ell
\ge\left(1+\frac{\varepsilon}{2}\right)
\left(1-\frac{\varepsilon}{6}\right)
\ge1+\frac{\varepsilon}{4}.
$$
Also, by~\eqref{eq:mass-degree-threshold} and $\lambda_\ell\ge5d/6$,
$$
K\le\frac{\varepsilon^2d}{1000}
\le\frac{\varepsilon\lambda_\ell}{24}.
$$

Thus Corollary~\ref{cor:root-growth} applies to the current host graph $J_\ell$ with parameter $\varepsilon/4$ and search parameters $p_1,K$.
For each possible $J_\ell$, fix a root supplied by the corollary and run a truncated search from this root using a fixed edge selection rule, stopping when $K$ vertices have been discovered or its component has been exhausted.
Denote the set of vertices discovered in this round by $B_\ell$.
Corollary~\ref{cor:root-growth} gives
$$
\Prob\bigl(|B_\ell|=K\mid\text{the preceding search record}\bigr)
\ge1-\exp\left(-\frac{\varepsilon^2}{288}\right)
\ge\frac{\varepsilon^2}{1000}.
$$
The last inequality follows from $1-e^{-x}\ge x/2$ for $0\le x\le1$, which gives
$1-e^{-\varepsilon^2/288}\ge\varepsilon^2/576\ge\varepsilon^2/1000$.
Delete $B_\ell$ and set
$$
R_{\ell+1}=R_\ell\cup B_\ell.
$$
This completes round $\ell$, and we proceed to the next round.

The vertex sets discovered in different rounds are pairwise disjoint.
Each set $B_\ell$ obtained in a successful search is connected by retained edges of $H_{p_1}$ and contains $K$ vertices,
so all its vertices belong to a component of the full random graph $H_{p_1}$ with at least $K$ vertices.
Sets obtained in different successful searches may belong to the same component, but they remain disjoint subsets of $S$.

Thus, for every percolation outcome,
$$
|S|\ge K\sum_{\ell=1}^T\one_{\{|B_\ell|=K\}}.
$$
The success events in different rounds need not be independent.
By the conditional success probability bound above and the law of total expectation,
$\E\one_{\{|B_\ell|=K\}}\ge\varepsilon^2/1000$ for every $\ell$.
Since $N\ge d\ge1000K/\varepsilon^2$, we have $\varepsilon^2N/(500K)\ge2$, and therefore
$$
T\ge\frac{\varepsilon^2N}{1000K}.
$$
Taking expectations, we obtain
$$
\E|S|\ge KT\frac{\varepsilon^2}{1000}
\ge\frac{\varepsilon^4N}{10^6}=\alpha N,
$$
completing the proof.
\end{proof}

Here $\alpha$ depends only on $\varepsilon$, and not on $K$. Thus we may increase $K$ to control the cost of merging components in the second round while keeping the coefficient in the linear expectation bound unchanged; this only requires a larger lower bound on $d$.

\subsection{Host edges among large components}

Let $S$ be the union of the vertex sets of the large components formed in the first round.
We need a lower bound on the number of host edges in $S$. Each component in $S$ contains a spanning tree, which gives a lower bound on the number of edges already retained in $S$.
The following argument from the proof of~\cite[Theorem~10]{KS} shows that, except on an event of small probability, every large vertex set containing this many retained edges must also span many host edges.

\begin{lemma}[Host edges among the vertices of large components]
\label{lem:large-component-edges}
Let $0<\alpha\le1$, let $H$ be a finite simple graph on $N\ge10/\alpha^2$ vertices, let $0<p<1$, and let $K\ge2$ be an integer.
Write $S$ for the set of vertices that belong to components of $H_p$ of order at least $K$.
If $\E|S|\ge\alpha N$, then
\eqnlabel{eq:large-component-edges}
$$
\E e_H(S)\ge\frac{\alpha^4N}{10^4p}.
\eqnmark
$$
\end{lemma}

\begin{proof}
Since $\E|S|\ge\alpha N$ and $|S|\le N$, we have
$$
\Prob\left(|S|\ge\frac{\alpha N}{2}\right)\ge\frac{\alpha}{2}.
$$
Thus $S$ contains many vertices with some positive probability. Whenever this happens, taking a spanning tree in each component of $H_p[S]$ gives
$$
e_{H_p}(S)\ge |S|-\frac{|S|}{K}\ge\frac{|S|}{2}.
$$
Hence many edges have already been retained among these vertices.

\textbf{Since each edge is retained only with probability $p$, retaining this many edges requires sufficiently many edges to begin with.}
Specifically, we will verify below that, outside an exceptional event of probability at most $\alpha/4$, every vertex set with $|U|\ge\alpha N/2$ has the following property:
$$
e_{H_p}(U)\ge\frac{|U|}{2}
\quad\Longrightarrow\quad
e_H(U)\ge\frac{\alpha^2}{1000p}|U|.
$$
This conclusion holds simultaneously for all large sets, so it also applies to the random set $S$.

The probability that $S$ is large is at least $\alpha/2$, whereas the exceptional event has probability at most $\alpha/4$. Therefore, with probability at least $\alpha/4$,
$$
e_H(S)\ge\frac{\alpha^2}{1000p}|S|
\ge\frac{\alpha^3N}{2000p}.
$$
Consequently,
$$
\E e_H(S)
\ge\frac{\alpha}{4}\cdot\frac{\alpha^3N}{2000p}
\ge\frac{\alpha^4N}{10^4p}.
$$
It remains to verify the sampling assertion above. Fix a set $U$ of $u$ vertices, where $u\ge\alpha N/2$. If it has fewer than $\alpha^2u/(1000p)$ host edges, then at most $\alpha^2u/1000$ edges remain on average after sampling, whereas at least $u/2$ would need to be retained. By the binomial upper-tail bound (Lemma~\ref{lem:binomial-tail}), this exceptional event has probability at most
$$
\left(\frac{2e\alpha^2}{1000}\right)^{u/2}
\le\left(\frac{\alpha}{12}\right)^u.
$$
There are at most $\binom Nu\le(6/\alpha)^u$ sets of $u$ vertices. Thus, even after taking a union bound over all possible sets, the probability of such an exception is at most
$$
\sum_{u=\lceil\alpha N/2\rceil}^{N}
\binom Nu\left(\frac{\alpha}{12}\right)^u
\le
\sum_{u=\lceil\alpha N/2\rceil}^{\infty}2^{-u}
\le 2^{1-\alpha N/2}
\le\frac{\alpha}{4},
$$
where the last step uses $N\ge10/\alpha^2$.
\end{proof}

\section{Total excess}
\label{sec:sprinkling}

Using the first-round estimates from Section~\ref{sec:components}, we expose an independent second round and bound the number of new edges that increase the total excess.
We combine these estimates to prove Theorem~\ref{thm:excess}, then apply McDiarmid's inequality to obtain a lower-tail bound on the original graph.

\subsection{Second-round exposure}

In the first round, $S$ comprises at most $N/K$ components.
When adding an independent second round of edges, we compare the number of new edges with the number needed to merge these components.

\begin{lemma}[Excess from second-round exposure]
\label{lem:sprinkling-excess}
Let $H$ be a finite simple graph with $N$ vertices and $m$ edges, and let $K\ge2$ be an integer.
Let $H_{p_1}$ and $H_{p_2}$ be obtained in two independent rounds of edge percolation with probabilities $p_1,p_2\in[0,1]$, respectively. Set
$$
q=p_1+p_2-p_1p_2.
$$
The union has the law of $H_q$, and we write $H_q$ for this union.
Let $S$ be the set of vertices in components of $H_{p_1}$ of order at least $K$. Then
\eqnlabel{eq:sprinkling-excess}
$$
\E X(H_q)
\ge p_2\E e_H(S)-p_1p_2m-\frac NK.
\eqnmark
$$
\end{lemma}

\begin{proof}
Let $Y$ count the edges with both endpoints in $S$ that are retained in the second round and absent in the first. Thus
$$
Y
= e(H_q[S])-e(H_{p_1}[S])
= e(H_{p_2}[S] \setminus H_{p_1}[S]),
$$
where adding these $Y$ edges one at a time to $H_{p_1}[S]$ yields $H_q[S]$.
Each added edge either merges two components or increases the total excess by $1$.
Since $H_{p_1}[S]$ has at most $N/K$ components, at most $N/K$ new edges can merge components.
Using $X(H_{p_1}[S])\ge0$, we obtain for every outcome
$$
\begin{aligned}
X(H_q)
&\ge X(H_q[S])\\
&\ge X(H_{p_1}[S])+Y-\kappa(H_{p_1}[S])\\
&\ge X(H_{p_1}[S])+Y-\frac NK\\
&\ge Y-\frac NK.
\end{aligned}
$$
The first inequality follows from monotonicity of total excess under the addition of vertices and edges.
It remains to bound $\E Y$ from below. We have
$$
\begin{aligned}
\mathbb EY
&=\mathbb E\Bigl[
e(H_{p_2}[S] \setminus H_{p_1}[S])
\Bigr]\\
&=\mathbb E\Bigl[
\mathbb E\Bigl[
e(H_{p_2}[S] \setminus H_{p_1}[S])
\;\Bigm|\;H_{p_1}
\Bigr]\Bigr]\\
&=\mathbb E\Bigl[
p_2\,e(H[S] \setminus H_{p_1}[S])
\Bigr]\\
&=p_2\mathbb E e_H(S)-p_2\mathbb E e_{H_{p_1}}(S)\\
&\ge p_2\mathbb E e_H(S)-p_1p_2m.
\end{aligned}
$$
The second equality is the law of total expectation. For the third, conditioning on $H_{p_1}$ fixes $S$ and the set of host edges in $S$ still absent after the first round. By independence of the two rounds, each of these edges is retained in the second round with probability $p_2$.
The last inequality uses $e_{H_{p_1}}(S)\le e(H_{p_1})$ and $\mathbb E e(H_{p_1})=p_1m$.
Taking expectations in $X(H_q)\ge Y-N/K$ and applying this bound on $\E Y$ proves the lemma.
\end{proof}

\subsection{Proof of Theorem~\ref{thm:excess}}

We now assemble the estimates from Sections~\ref{sec:components} and~\ref{sec:sprinkling} to prove Theorem~\ref{thm:excess}.

\begin{proof}[Proof of Theorem~\ref{thm:excess}]
First suppose $0<\varepsilon\le1$. Choose
$$
\alpha=\frac{\varepsilon^4}{10^6},\qquad
\eta=\frac{\varepsilon\alpha^4}{10^5}.
$$
These two constants depend only on $\varepsilon$ and satisfy $0<\eta\le1$.
Next choose $K$, and then set the average degree threshold:
$$
K=\left\lceil\frac2\eta\right\rceil,\qquad
d_{\mathrm{ex}}=\frac{1000K}{\varepsilon^2}.
$$
Thus $K\ge2$ and $d_{\mathrm{ex}}>1+\varepsilon$.
For all $d\ge d_{\mathrm{ex}}$, the degree condition of Lemma~\ref{lem:large-mass} holds and
$$
\frac1K\le\frac\eta2,\qquad
\frac{3\varepsilon}{8d}
\le\frac{3\varepsilon^3}{8000K}
\le\frac1K\le\frac\eta2.
$$

Let $G$ be a finite simple graph on $n$ vertices with average degree $d\ge d_{\rm ex}$.
Set
$$
D=\left\lceil\frac{8d}{\varepsilon}\right\rceil,
$$
and apply the vertex-splitting lemma (Lemma~\ref{lem:splitting}) with this threshold to obtain a graph $H$ satisfying
$$
\begin{gathered}
n\le N:=|V(H)|\le(1+\varepsilon/8)n,\\
d(H)\ge(1-\varepsilon/8)d,\qquad
\Delta(H)\le\frac{10d}{\varepsilon}.
\end{gathered}
$$
The maximum degree bound uses $D\le8d/\varepsilon+1\le10d/\varepsilon$.
Vertex splitting preserves the edge count, so $e(H)=e(G)=nd/2$.
Since $G$ is simple, $N\ge n\ge d+1$.
Perform two independent percolation rounds on $H$ with
$$
p_1=\frac{1+\varepsilon/2}{d},\qquad
p_2=\frac{\varepsilon}{2d},\qquad
q=p_1+p_2-p_1p_2\le\frac{1+\varepsilon}{d}.
$$
Let $S$ be the set of vertices in components of $H_{p_1}$ of order at least $K$.
Lemma~\ref{lem:large-mass} gives $\E|S|\ge\alpha N$.

By the choice of parameters,
$$
N\ge d\ge K\ge\frac{10}{\alpha^2},
$$
so the order condition in the host-edge lemma is also satisfied.
Lemma~\ref{lem:large-component-edges} gives
$$
\E e_H(S)\ge\frac{\alpha^4N}{10^4p_1}.
$$
By $0<\varepsilon\le1$ and the definition of $\eta$, the main term satisfies
$$
\frac{p_2}{p_1}\frac{\alpha^4}{10^4}
=\frac{\varepsilon}{2+\varepsilon}\frac{\alpha^4}{10^4}
\ge2\eta.
$$
Lemma~\ref{lem:sprinkling-excess} now yields
$$
\begin{aligned}
\frac{\E X(H_q)}N
&\ge\frac{p_2}{p_1}\frac{\alpha^4}{10^4}
  -\frac{p_1p_2nd}{2N}-\frac1K\\
&\ge 2\eta-\frac{3\varepsilon}{8d}-\frac1K\\
&\ge2\eta-\frac\eta2-\frac\eta2=\eta.
\end{aligned}
$$
The second line uses the main-term bound above, $n\le N$, and $1+\varepsilon/2\le3/2$. The last line uses the bounds on the two error terms above.

Vertex splitting cannot increase the total excess, and increasing the retention probability can only increase its expectation.
Thus, for every $p\ge(1+\varepsilon)/d$,
$$
\E X(G_p)\ge\E X(G_q)\ge\E X(H_q)
\ge\eta N\ge\eta n.
$$

For $\varepsilon>1$, use the result for $\varepsilon_0=1$, keeping the same $\eta$ and increasing the average degree threshold to a value strictly larger than $1+\varepsilon$.
Then $p\ge(1+\varepsilon)/d\ge2/d$, so monotonicity gives the required bound. All constants depend only on $\varepsilon$.
\end{proof}

\subsection{A lower-tail bound}

Theorem~\ref{thm:excess} gives a lower bound on the expected total excess.
The bounded differences property of the total excess yields a lower-tail estimate, as in~\cite[Proposition~8]{KS}.
We use Lemma~\ref{lem:mcdiarmid} to bound the probability that the total excess falls below half the given lower bound.

\begin{lemma}[A lower-tail bound for the total excess]
\label{lem:concentration}
Let $G$ be a finite simple graph on $n$ vertices with average degree $d>0$, and let $p\in(0,1)$.
If $\E X(G_p)\ge\eta n$ for some $\eta>0$, then
\eqnlabel{eq:concentration}
$$
\Prob\bigl(X(G_p)<\eta n/2\bigr)
\le\exp\left(-\frac{\eta^2n}{4(pd+\eta/3)}\right).
\eqnmark
$$
\end{lemma}

\begin{proof}
Write $X=X(G_p)$ and $m=e(G)=nd/2$. The variable $X$ is a function of the independent retention states of the $m$ host edges.
Adding an edge between two components increases the edge count by $1$ and decreases the component count by $1$, leaving the total excess unchanged.
Adding an edge within a component increases the total excess by $1$.
Thus changing the state of one edge changes $X$ by at most $1$.
Applying Lemma~\ref{lem:mcdiarmid} with $t=\eta n/2$ and using $\E X\ge\eta n$ and $mp=pdn/2$, we obtain
$$
\begin{aligned}
\Prob(X<\eta n/2)
&\le\Prob(X\le\E X-\eta n/2)\\
&\le\exp\left(-\frac{(\eta n/2)^2}{2(pdn/2+\eta n/6)}\right)\\
&=\exp\left(-\frac{\eta^2n}{4(pd+\eta/3)}\right).
\end{aligned}
$$
\end{proof}

\section{Proof of Theorem~\ref{thm:cycle}}
\label{sec:cycle-proof}

We work on the original host graph $G$ throughout this section. The expectation and lower-tail bounds from Section~\ref{sec:sprinkling} give a linear lower bound on the total excess with high probability.
We use DFS to relate these surplus edges to cycle length, as in~\cite[Section~5.3]{KS}.
The argument uses only the total number of surplus edges and does not require locating a large component in advance.

\begin{proof}[Proof of Theorem~\ref{thm:cycle}]
Fix $\varepsilon>0$. Choose constants $d_{\mathrm{ex}}>1+\varepsilon$ and $\eta>0$ such that the conclusion of Theorem~\ref{thm:excess} holds, and assume without loss of generality that $\eta\le1$. Set
\eqnlabel{eq:constants}
$$
d_0=\left\lceil d_{\mathrm{ex}}\right\rceil,
\qquad
\gamma=\frac{\eta}{4(1+\varepsilon)}.
\eqnmark
$$
Let $G$ be a finite simple graph on $n$ vertices with average degree $d\ge d_0$. By monotonicity of the existence of a long cycle in the retention probability, it suffices to consider
$$
p=\frac{1+\varepsilon}{d}\in(0,1).
$$
Write $X=X(G_p)$.

Run a full-graph DFS on $G_p$ according to the rules in Section~\ref{subsec:dfs}. Let $F$ be the resulting rooted spanning forest and $R$ the set of host edges left unexposed when the search ends. By the search rules, the exposed retained edges are precisely the edges of $F$, so all other retained edges belong to $R$. Hence
\eqnlabel{eq:dfs-excess}
$$
X=|R\cap E(G_p)|.
\eqnmark
$$
The complete search record consists of the edges exposed by DFS, in order, together with their retention states. Conditioning on any possible complete search record determines $F$, $R$, and the states of all exposed edges, while the retention states of the edges in $R$ remain unexposed. Since the search rules depend only on previously exposed information, changing the states of these unexposed edges does not change the search record. Thus, conditioned on the record, they remain mutually independent, each retained with probability $p$. At this point, $X$ is determined by the retention states of these unexposed edges.

Moreover, every edge in $R$ joins a vertex of $F$ to one of its ancestors. Indeed, if $uv\in R$ and $u$ is discovered first, then $v$ must be discovered before $u$ is popped from the stack; otherwise, $uv$ would be exposed before $u$ is popped. Thus $v$ is a descendant of $u$.

Let $d_F(u,v)$ be the number of edges in the unique path between $u$ and $v$ in their common search tree. Each retained edge $uv\in R$ forms a cycle of length $d_F(u,v)+1$ with this path. Define
$$
R_{<\gamma d}
=\{uv\in R:d_F(u,v)+1<\gamma d\},
\qquad
Z=|R_{<\gamma d}\cap E(G_p)|.
$$
If $X\ge\eta n/2$ and $Z<\eta n/2$, then at least one retained edge belongs to $R\setminus R_{<\gamma d}$, and it forms a cycle of length at least $\gamma d$ with the corresponding tree path. Therefore,
$$
\{G_p\text{ contains no cycle of length at least }\gamma d\}
\subseteq
\{X<\eta n/2\}\cup\{Z\ge\eta n/2\}.
$$
We now bound the probabilities of the two events on the right separately.

First, Theorem~\ref{thm:excess} gives $\E X\ge\eta n$. Set
$$
a=\frac{\eta^2}{20(1+\varepsilon)}.
$$
By Lemma~\ref{lem:concentration}, together with $pd=1+\varepsilon$ and $\eta\le1$, we obtain
$$
\Prob(X<\eta n/2)\le e^{-an}.
$$
Next, we bound $\Prob(Z\ge\eta n/2)$ from above. Assign each edge of $R_{<\gamma d}$ to its descendant endpoint. For each vertex, there is at most one ancestor at each distance, and fewer than $\gamma d$ ancestors whose distance plus $1$ is less than $\gamma d$. Since $G$ is simple,
$$
|R_{<\gamma d}|\le\gamma dn.
$$
Conditioned on the complete search record, $R_{<\gamma d}$ is determined, and its edges remain independent, each retained with probability $p$. Therefore,
$$
\E[Z\mid\text{search record}]
=p|R_{<\gamma d}|
\le p\gamma dn
=\frac{\eta n}{4}.
$$
By Markov's inequality and the conditional independence above,
$$
\begin{aligned}
\Prob(Z\ge\eta n/2\mid\text{search record})
&\le 2^{-\eta n/2}\E[2^Z\mid\text{search record}]\\
&=2^{-\eta n/2}(1+p)^{|R_{<\gamma d}|}\\
&\le e^{-(2\log2-1)\eta n/4}
\le e^{-\eta n/12},
\end{aligned}
$$
where we used $1+p\le e^p$ and $2\log2-1>1/3$. Averaging over the search record gives
$$
\Prob(Z\ge\eta n/2)\le e^{-\eta n/12}.
$$
Finally, $0<\eta\le1$ implies $a\le\eta/12$. Combining the event inclusion above with a union bound, we obtain
$$
\begin{aligned}
&\Prob\bigl(G_p\text{ contains no cycle of length at least }\gamma d\bigr)\\
&\qquad\le e^{-an}+e^{-\eta n/12}
\le 2e^{-an}.
\end{aligned}
$$
Since $d_0$, $\gamma$, and $a$ depend only on $\varepsilon$, the theorem follows.
\end{proof}

\section{Concluding remarks}
\label{sec:conclusion}

It is natural to ask whether similar thresholds govern the appearance of more general subgraphs under an average-degree assumption.

\paragraph{The Erdős--Sós problem after percolation.}
Long paths are a special case of tree embeddings.
Christoph--Müyesser--Wigderson proposed the following robust version of the approximate Erdős--Sós conjecture for embedding trees on nearly $d$ vertices after random edge deletion.

\begin{conjecture}[{Christoph--Müyesser--Wigderson~\cite[Conjecture~9.1]{CMWrobust}}]
For every $\eta\in(0,1)$, there is a constant $K>0$ depending only on $\eta$ for which the following holds.
Let $G$ be a finite simple graph of average degree $d$ on $n$ vertices, and let $T$ be a fixed tree with
$|V(T)|=\lfloor(1-\eta)d\rfloor$ and maximum degree at most $\Delta$.
If $p\in[K\Delta/d,1]$, then
$$
\Prob(T\subseteq G_p)=1-o(1),
$$
where $o(1)$ tends to $0$ as $n\to\infty$.
\end{conjecture}

Here $\Delta$ may vary, while $K$ is independent of $\Delta$.
For a fixed maximum-degree bound, one can also ask that the same random graph contain every member of an entire tree family simultaneously. This property is called \emph{universality}.
Alon--Krivelevich--Sudakov~\cite[Theorem~1.1]{AKStrees} proved that,
for fixed $\eta\in(0,1)$ and an integer $\Delta\ge2$, if $C=C(\eta,\Delta)$ is sufficiently large,
then $G(n,C/n)$ contains, with high probability, every tree on at most $\lfloor(1-\eta)n\rfloor$ vertices
with maximum degree at most $\Delta$.
The following result of Araújo--Moreira--Pavez-Signé further allows arbitrary deletion of a proportion of the random graph's edges,
with the remaining edge proportion controlling the size of the trees that can be embedded.

\begin{theorem}[{Araújo--Moreira--Pavez-Signé~\cite[Theorem~1.3]{AMP}}]
\label{thm:known-tree-resilience}
For every fixed integer $\Delta\ge3$ and parameters satisfying $\rho,\delta>0$ and $\rho+\delta<1$,
there exists $C=C(\Delta,\rho,\delta)>0$ such that, for every $p\in[C/n,1]$,
with probability $1-o(1)$ the random graph $\Gamma\sim G(n,p)$ satisfies the following property. Whenever
$$
e(H)>(\rho+\delta)e(\Gamma)
$$
holds for a subgraph $H\subseteq\Gamma$, that subgraph contains every tree with $\lfloor\rho n\rfloor$ edges
and maximum degree at most $\Delta$. Here $o(1)$ tends to $0$ as $n\to\infty$.
\end{theorem}

Using the preceding result, Mirabi~\cite[Theorems~1.2 and~1.4]{Mirabi}
proved forest universality for dense host graphs on $O(d)$ vertices and for host graphs in which every component has vertex cover number $O(d)$.
For fixed $\eta\in(0,1)$ and a maximum-degree bound $\Delta$,
if the host graph has average degree at least $d$, where $d$ is sufficiently large, and $p\ge K/d$,
then $G_p$ contains, with high probability, every forest on at most $\lfloor(1-\eta)d\rfloor$ vertices
with maximum degree at most $\Delta$.
Here $K$ may depend on $\eta,\Delta$ and on the constants implicit in the preceding $O(d)$ conditions.

These results still require density or vertex-cover assumptions on the host graph.
This leaves open the corresponding question for arbitrary host graphs of large average degree.
For every $\eta\in(0,1)$ and integer $\Delta\ge2$, are there constants $K,d_0>0$ such that the following holds?
For every sequence of $n$-vertex graphs $G$ of average degree $d\ge d_0$ and retention probabilities $p\in[K/d,1]$, the probability that $G_p$ contains every tree on at most $\lfloor(1-\eta)d\rfloor$ vertices with maximum degree at most $\Delta$ tends to $1$ as $n\to\infty$.
Here $K,d_0$ depend only on $\eta,\Delta$.
When $\Delta=2$, the trees in question are paths, and the long-cycle result of Christoph, M\"uyesser and Wigderson~\cite{CMWrobust} already gives an affirmative answer.
In general, the requirement of simultaneous embedding does not follow automatically from a result for a fixed tree.

\noindent\textbf{AI statement.}
The core ideas and the main proof in Sections~\ref{sec:components}--\ref{sec:cycle-proof}---in particular, combining vertex splitting with repeated truncated searches to handle the average-degree hypothesis---are due to the author. During the preparation of this manuscript, the author used OpenAI Codex for discussing mathematical arguments, checking proofs, and editing the exposition. An initial draft of the alternative, logically independent branching-process argument in Appendix~\ref{app:branching} was produced in conversation with GPT~6~Astra, which the author subsequently simplified, reorganized, and verified in full. The author takes full responsibility for the mathematical correctness and final wording of both the main text and the appendix.

\appendix

\section{A branching process proof}
\label{app:branching}

This appendix gives an alternative proof of Theorem~\ref{thm:excess} and proves the quantitative strengthening
in Proposition~\ref{prop:quantitative-excess}.

Branching processes have been used to study components in inhomogeneous random graphs and giant components in percolation on dense graph sequences; see Bollob\'as, Janson and Riordan~\cite{BJR} and Bollob\'as, Borgs, Chayes and Riordan~\cite{BBCR}.

Let $G$ be a finite simple graph of average degree $d$ on $n$ vertices, and let $0<p<1$.
In a component of order $k$, each vertex contributes $1/k$ to the sum of reciprocal component sizes, so the total contribution is $1$.
Thus, the definition of total excess and $\E e(G_p)=pnd/2$ give
$$
\begin{aligned}
\frac{\E X(G_p)}n
&=\frac{pd}{2}-1+\frac{\E\kappa(G_p)}n\\
&=\frac{pd}{2}-1+\frac1n\sum_{i=1}^n\E\frac1{|C_{G_p}(i)|}.
\end{aligned}
$$
The desired expectation bound therefore reduces to a lower bound on the sum of expected reciprocal component sizes.

To obtain this bound, we first search the entire component of a vertex and couple this search with a multitype Poisson branching process,
whose total progeny is at least the size of the component. Taking reciprocals and then expectations
reduces the problem to estimating reciprocal moments of the total progeny.
We then match the extinction probability of each type to that of a single-type process and complete the comparison using a mean-parameter bound.
We retain the notation $q(c)$ and $\Psi(c)$ from~\eqref{eq:scalar-comparison}.

\subsection{Multitype Poisson branching processes}
\label{app:process}

Let $\mathbf B=(B_{ij})_{i,j\in[N]}$ be a finite nonnegative matrix.
A \emph{multitype Poisson branching process} with mean offspring matrix $\mathbf B$ is a random rooted family tree in which each individual has a type in $[N]$, and an individual of type $i$ independently produces, for each $j$,
$\operatorname{Poisson}(B_{ij})$ offspring of type $j$. Different individuals reproduce independently.
Starting from a root of a specified type, we apply this rule generation by generation, allowing the family tree to be infinite.
Arbitrarily many individuals may have the same type. Each individual has almost surely finitely many offspring,
so the family tree is finite if and only if some generation is empty. This event is called \emph{extinction}.

Write $i$ for the type of the root and $T_i$ for the total progeny (including the root), with the convention $1/\infty=0$.
Let
$$
q_i=\Prob(T_i<\infty),\qquad
f_i(z)=\E[z^{T_i};\,T_i<\infty]
=\sum_{k\ge1}\Prob(T_i=k)z^k\quad(0\le z<1).
$$
Here $f_i$ accounts only for finite family trees, so $f_i(1-)=q_i$ may be less than $1$.
The probability that the root has no offspring is $\exp(-\sum_jB_{ij})>0$, so $q_i>0$, and
$0<f_i(z)\le z<1$ for $0<z<1$.

Take an individual $u_i$ of type $i$ as the root, and denote its number of offspring of type $j$ by $Y_{u_i,j}$.
Conditional on these offspring counts, the subtrees generated by the offspring are independent, and the generating function for the finite part of a subtree of type $j$ is $f_j$.
The whole tree is finite if and only if all these subtrees are finite. Decomposing at the first generation,
and then using the independence of the offspring counts of different types and the generating function of the Poisson distribution, we obtain
\eqnlabel{eq:app-pgf}
$$
\begin{aligned}
f_i(z)
&=z\,\E\prod_j f_j(z)^{Y_{u_i,j}}\\
&=z\prod_j\E\bigl[f_j(z)^{Y_{u_i,j}}\bigr]\\
&=z\prod_j\exp\bigl(B_{ij}(f_j(z)-1)\bigr)\\
&=z\exp\left(\sum_jB_{ij}(f_j(z)-1)\right).
\end{aligned}
\eqnmark
$$
This standard equation also appears in S\"oderberg~\cite[Section III.B, equations (5)--(6)]{Soderberg}.
Letting $z\uparrow1$ and applying monotone convergence gives the extinction probability equation
\eqnlabel{eq:app-extinction}
$$
q_i=\exp\left(\sum_jB_{ij}(q_j-1)\right).
\eqnmark
$$
Iterate the right-hand side starting from the zero vector. The $m$th iterate is the vector of probabilities that generation $m$ is empty,
and its limit is $\mathbf q=(q_i)$. Since the right-hand side is coordinatewise nondecreasing,
$\mathbf q$ is the coordinatewise smallest solution of this equation in $[0,1]^N$.

When $N=1$ and $\mathbf B=(c)$, this is the single-type $\operatorname{Poisson}(c)$ process.
The function $s\mapsto e^{c(s-1)}-s$ is strictly convex, positive at $s=0$, and zero at $s=1$.
If $c>1$, it is negative immediately to the left of $1$, and hence has exactly one zero in $[0,1)$.
If $c=1$, it is positive throughout $[0,1)$. Together with the smallest-solution property,
this shows that its extinction probability is precisely $q(c)$ as defined in the main text, with $q(1)=1$.

\begin{lemma}[Monotonicity and convexity of the single-type function]
\label{lem:app-psi}
$\Psi$ is strictly increasing and strictly convex on $[1,\infty)$, and $\Psi(1)=0$.
\end{lemma}

\begin{proof}
For $c>1$, the extinction probability equation and $-\log q(c)<q(c)^{-1}-1$ give $cq(c)<1$.
Implicit differentiation and the definition of $\Psi$ yield
$$
\begin{aligned}
q'(c)&=-\frac{q(c)(1-q(c))}{1-cq(c)}<0,\\
\Psi'(c)&=\frac{1-q(c)^2}{2}+(1-cq(c))q'(c)
=\frac{(1-q(c))^2}{2}>0,\\
\Psi''(c)&=-(1-q(c))q'(c)
=\frac{q(c)(1-q(c))^2}{1-cq(c)}>0.
\end{aligned}
$$
Moreover, the monotonicity of $q$ and the extinction probability equation give $q(c)\to1$ as $c\downarrow1$, and hence $\Psi(c)\to\Psi(1)=0$; together with the derivatives above, this proves the claim.
\end{proof}

\subsection{A dominating coupling}
\label{app:coupling}

In the coupling, a host edge being exposed is declared retained if and only if the corresponding $\operatorname{Poisson}(t)$ offspring count is nonzero.
Matching the retention probability $p$ therefore requires $1-e^{-t}=p$, which gives $t=-\log(1-p)$.

\begin{lemma}
\label{lem:app-coupling}
Let $G$ be a finite simple graph on vertex set $[n]$, let $0<p<1$, and set
$$
t=-\log(1-p),\qquad \mathbf B=t\mathbf A_G,
$$
where $\mathbf A_G$ is the adjacency matrix. For each fixed $i\in[n]$,
$|C_{G_p}(i)|$ can be coupled with the total progeny of the process with root type $i$, denoted by $T_i$, so that
$|C_{G_p}(i)|\le T_i$. Consequently,
\eqnlabel{eq:app-components}
$$
\E\kappa(G_p)\ge\sum_{i=1}^n\E\frac1{T_i}.
\eqnmark
$$
\end{lemma}

\begin{proof}
Fix $i$ and start from $i$, using the single-component search rules of Section~\ref{subsec:dfs},
generating the family tree as needed. The root individual $u_i$ represents the graph vertex $i$.
Whenever a new vertex $j$ is discovered, assign it an individual of type $j$, denoted by $u_j$, as its representative individual.
The choice of a representative individual uses only previously exposed information and does not involve that individual's own reproduction.

When the search needs to expose a host edge $jk$ joining a discovered vertex $j$ to an undiscovered vertex $k$,
generate the previously unexposed offspring count of the representative individual $u_j$ for type $k$,
$$
Y_{u_j,k}\sim\operatorname{Poisson}(t),
$$
independently of all previously exposed information, and declare $jk$ retained if and only if $Y_{u_j,k}\ge1$.
If the edge is retained, choose one of these offspring of type $k$ as $u_k$ and continue the search.
Each host edge is exposed at most once, and each offspring count of each type for each representative individual is also exposed at most once.
Since the choice of a representative individual does not involve its own reproduction, conditional on the previous information,
the offspring count used at this step still has the Poisson distribution specified above. In particular,
$$
\Prob(jk\text{ is retained}\mid\text{previously exposed information})=1-e^{-t}=p.
$$
The retention status of each newly exposed edge has conditional distribution $\operatorname{Bernoulli}(p)$,
and the procedure follows the single-component search rules of Section~\ref{subsec:dfs}.
It therefore gives a single-component search in $G_p$ starting from vertex $i$.
Run the search until the component containing the root has been fully searched. The discovered vertex set is then exactly $C_{G_p}(i)$.

To complete the family tree, retain all individuals, offspring counts, and parent--child relationships already generated,
and for each representative individual $u_j$, independently generate its previously unexposed number of offspring of type $h$
according to $\operatorname{Poisson}(t(\mathbf A_G)_{jh})$.
The reproduction of every individual not chosen as a representative individual remains unexposed. Starting from these individuals, continue reproduction independently according to their respective types.
This procedure only changes the order in which the independent offspring counts are exposed, so the completed family tree
has the distribution specified by the mean offspring matrix $t\mathbf A_G$.
Each discovered graph vertex corresponds to a distinct individual in the family tree, giving $|C_{G_p}(i)|\le T_i$.
Finally, taking expectations in the identity
$$
\kappa(G_p)=\sum_{i=1}^n\frac1{|C_{G_p}(i)|}
$$
which holds for every graph, yields the conclusion. Each summand uses only the coupling for its own root $i$. Taking the sum of expectations therefore requires no joint coupling over all roots.
\end{proof}

\subsection{Reciprocal moments and parameter comparison}
\label{app:comparison}

In what follows, let $\mathbf B$ be an $N\times N$ symmetric nonnegative matrix, and denote its average row sum by
$$
b=\frac1N\sum_{i,j}B_{ij}.
$$
We first express the reciprocal moments of the total progeny in terms of the extinction probabilities.

\begin{lemma}[Reciprocal moment identity]
\label{lem:app-reciprocal}
With the notation above,
\eqnlabel{eq:app-reciprocal}
$$
\sum_{i=1}^N\E\frac1{T_i}
=\sum_{i=1}^Nq_i-\frac12\sum_{i,j}B_{ij}q_iq_j.
\eqnmark
$$
\end{lemma}

This is the finite-type case of the identity of Hu and Sun~\cite[Theorem 7.2 and Remark 7.5]{HuSun}. We derive it directly from the generating functions.

\begin{proof}
Termwise integration of a nonnegative series gives
$$
\E\frac1{T_i}
=\sum_{k\ge1}\frac{\Prob(T_i=k)}k
=\int_0^1\frac{f_i(z)}z\,\mathrm dz.
$$
For $0<z<1$, the power series for $f_i$ and its derivative both converge, and $f_i(z)>0$.
Taking logarithms in~\eqref{eq:app-pgf}, differentiating, multiplying by $f_i(z)$, and summing over $i$ gives
$$
\begin{aligned}
\sum_i\frac{f_i(z)}z
&=\sum_i f_i'(z)-\sum_{i,j}B_{ij}f_i(z)f_j'(z)\\
&=\frac{\mathrm d}{\mathrm dz}
\left(\sum_i f_i(z)-\frac12\sum_{i,j}B_{ij}f_i(z)f_j(z)\right),
\end{aligned}
$$
where the last step uses $B_{ij}=B_{ji}$.
First integrate over $[a,u]\subset(0,1)$, and then let $a\downarrow0$.
Since $0\le f_i(a)\le a$ and $f_i(z)/z\le1$, the antiderivative at the lower endpoint tends to zero, so
$$
\sum_i\int_0^u\frac{f_i(z)}z\,\mathrm dz
=\sum_i f_i(u)-\frac12\sum_{i,j}B_{ij}f_i(u)f_j(u).
$$
Finally, let $u\uparrow1$. By monotone convergence, the left-hand side tends to the sum of the reciprocal moments,
while $f_i(u)\to q_i$ shows that the right-hand side tends to the required expression.
The argument also covers critical types since it allows $\E T_i$ to be infinite.
\end{proof}

We next study $b/2-1+\frac1N\sum_i\E(1/T_i)$ in order to use the reciprocal moment estimate to bound the excess of the original graph from below.
In the graph coupling of Lemma~\ref{lem:app-coupling}, we have $\mathbf B=t\mathbf A_G$, $N=n$, and $b=td$; by the total excess identity and this coupling, subtracting the correction $d(t-p)/2$ from this expression gives a lower bound on $\E X(G_p)/n$.
For now, we continue to work with a general symmetric nonnegative matrix $\mathbf B$.

By symmetry and~\eqref{eq:app-extinction}, the reciprocal moment identity further gives
\eqnlabel{eq:app-q-expression}
$$
\begin{aligned}
\frac b2-1+\frac1N\sum_i\E\frac1{T_i}
&=\frac1{2N}\sum_{i,j}B_{ij}(1-q_iq_j)-\frac1N\sum_i(1-q_i)\\
&=\frac1{2N}\sum_i(1+q_i)\sum_jB_{ij}(1-q_j)
  -\frac1N\sum_i(1-q_i)\\
&=\frac1N\sum_i\left[-\frac{1+q_i}{2}\log q_i-(1-q_i)\right].
\end{aligned}
\eqnmark
$$
On the other hand, substituting the single-type extinction probability equation into the definition of $\Psi$ gives
$$
\Psi(c)=-\frac{1+q(c)}2\log q(c)-(1-q(c)),\qquad c\ge1.
$$
The two expressions above have the same form, suggesting that we match each $q_i$ to a single-type process with the same extinction probability.
For $q_i<1$, we obtain $x_i$ by solving $q_i=e^{-x_i(1-q_i)}$; when $q_i=1$, we take the value $x_i=1$ given by continuous extension. This defines the \emph{equivalent single-type parameter}
\eqnlabel{eq:app-effective}
$$
x_i=
\begin{cases}
-\log q_i/(1-q_i),&q_i<1,\\
1,&q_i=1.
\end{cases}
\eqnmark
$$
If $q_i<1$, then $-\log q_i>1-q_i$, so $x_i>1$.
By uniqueness of the solution of the single-type equation in $[0,1)$, we have $q(x_i)=q_i$.
When $q_i=1$, the identity $q(1)=1$ again gives $q(x_i)=q_i$.
Thus~\eqref{eq:app-q-expression} can be written as
\eqnlabel{eq:app-psi-average}
$$
\frac b2-1+\frac1N\sum_i\E\frac1{T_i}=\frac1N\sum_i\Psi(x_i).
\eqnmark
$$

When $b>1$, since $\Psi$ is increasing and convex, to show that the right-hand side is at least $\Psi(b)$ it suffices to prove that the mean of the equivalent parameters is at least $b$.

\begin{lemma}[Mean-parameter bound]
\label{lem:app-mean}
For any finite symmetric nonnegative matrix $\mathbf B$, the parameters above satisfy $\sum_i x_i\ge Nb$.
\end{lemma}

\begin{proof}
If all $q_i<1$, we could take logarithms in the extinction probability equation~\eqref{eq:app-extinction}, divide by $1-q_i$, and then pair terms using symmetry to obtain the desired mean-parameter bound.
To include the case $q_i=1$, we first carry out the same calculation with the generating functions for $0<z<1$, and then let $z\uparrow1$.
By $0<f_i(z)\le z<1$, equation~\eqref{eq:app-pgf} gives
$$
\begin{aligned}
\sum_i\frac{-\log f_i(z)}{1-f_i(z)}
&=(-\log z)\sum_i\frac1{1-f_i(z)}
  +\sum_{i,j}B_{ij}\frac{1-f_j(z)}{1-f_i(z)}\\
&\ge\frac12\sum_{i,j}B_{ij}
\left(\frac{1-f_j(z)}{1-f_i(z)}+\frac{1-f_i(z)}{1-f_j(z)}\right)
\ge\sum_{i,j}B_{ij}.
\end{aligned}
$$
Here we first drop a nonnegative term, then use symmetry and $r+r^{-1}\ge2$.
Let $z\uparrow1$. If $q_i<1$, the $i$th term on the left-hand side tends to $-\log q_i/(1-q_i)=x_i$.
If $q_i=1$, then by $\lim_{u\uparrow1}(-\log u)/(1-u)=1$ it still tends to $x_i$.
Since there are finitely many types, taking the limit term by term proves the claim.
\end{proof}

\begin{lemma}[Comparison via the average row sum]
\label{lem:app-matrix}
If $\mathbf B$ is a symmetric nonnegative matrix with average row sum $b>1$, then
\eqnlabel{eq:app-matrix}
$$
\frac b2-1+\frac1N\sum_i\E\frac1{T_i}\ge\Psi(b).
\eqnmark
$$
Equality holds if and only if every row of $\mathbf B$ has sum $b$.
\end{lemma}

\begin{proof}
By~\eqref{eq:app-psi-average}, Jensen's inequality, and Lemma~\ref{lem:app-mean},
$$
\frac b2-1+\frac1N\sum_i\E\frac1{T_i}
=\frac1N\sum_i\Psi(x_i)
\ge\Psi\left(\frac1N\sum_i x_i\right)\ge\Psi(b).
$$
If equality holds, the strict convexity and strict monotonicity of $\Psi$ force $x_i=b>1$ for all types,
and hence $q_i=q(b)<1$ for all types. The extinction probability equation gives, for each $i$,
$$
\sum_jB_{ij}=\frac{-\log q(b)}{1-q(b)}=b.
$$
Conversely, if every row has sum $b$, then the total offspring count of each individual has distribution $\operatorname{Poisson}(b)$.
Ignoring the types therefore gives a single-type process, so $q_i=q(b)$ and $x_i=b$, and
\eqref{eq:app-psi-average} yields equality.
\end{proof}

\subsection{Proofs of the excess bounds}
\label{app:quantitative}

\begin{proof}[Proof of Proposition~\ref{prop:quantitative-excess}]
Let $G$ be a finite simple graph with average degree $d>c>1$ and order $n$, and set $p=c/d$,
$t=-\log(1-p)$, and $\mathbf B=t\mathbf A_G$.
This matrix is symmetric and nonnegative, with average row sum $b=td\ge pd=c>1$.
By $X(G_p)=e(G_p)-n+\kappa(G_p)$ and $\E e(G_p)=pnd/2$,
together with Lemmas~\ref{lem:app-coupling} and~\ref{lem:app-matrix},
$$
\begin{aligned}
\frac{\E X(G_p)}n
&\ge\frac{pd}{2}-1+\frac1n\sum_i\E\frac1{T_i}\\
&=\left(\frac{td}{2}-1+\frac1n\sum_i\E\frac1{T_i}\right)-\frac d2(t-p)\\
&\ge\Psi(td)-\frac d2(t-p)\ge\Psi(c)-\frac d2(t-p).
\end{aligned}
$$
The last inequality uses the monotonicity of $\Psi$. Moreover, since
$$
t-p=\sum_{k\ge2}\frac{p^k}{k}
\le\frac{p^2}{2(1-p)},
$$
we have
$$
\frac{\E X(G_{c/d})}n
\ge\Psi(c)-\frac{dp^2}{4(1-p)}
=\Psi(c)-\frac{c^2}{4(d-c)}.
$$
This proves the proposition.
\end{proof}

To obtain Theorem~\ref{thm:excess}, fix $\varepsilon>0$ and set $c=1+\varepsilon$.
By Lemma~\ref{lem:app-psi}, we have $\Psi(c)>0$. For example, take
$$
\eta=\frac{\Psi(c)}2,\qquad
d_{\mathrm{ex}}=c+\frac{c^2}{2\Psi(c)}.
$$
Then, whenever $d\ge d_{\mathrm{ex}}$, the error term above is at most $\Psi(c)/2$,
and hence $\E X(G_{c/d})\ge\eta n$.
By the monotonicity of total excess under edge addition and the monotone coupling of independent edge percolation, for every $p\in[c/d,1]$ we have
$$
\E X(G_p)\ge\E X(G_{c/d})\ge\eta n,
$$
completing the second proof of the theorem.

\end{document}